\documentclass[11pt,a4paper]{article}
\usepackage[T1]{fontenc}
\usepackage{lmodern}
\usepackage[margin=27mm]{geometry}
\usepackage{amsmath,amssymb,amsthm,mathtools}
\usepackage{microtype,booktabs,graphicx}
\usepackage{xcolor}
\usepackage[colorlinks=true,linkcolor=blue!45!black,citecolor=blue!45!black,urlcolor=blue!45!black]{hyperref}
\usepackage{enumitem}
\hypersetup{pdftitle={Sharp locality costs for prescribed cochain transport on cycles},pdfauthor={Qiushuang Liu and Ning Zhang},pdfsubject={Support-dependent and conservative correction of prescribed cochain transport},pdfkeywords={cochain transport, locality, conservation, discrete torsion, Pareto frontier}}
\setlist{topsep=4pt,itemsep=3pt,parsep=0pt}
\numberwithin{equation}{section}
\newtheorem{theorem}{Theorem}[section]
\newtheorem{proposition}[theorem]{Proposition}
\newtheorem{corollary}[theorem]{Corollary}
\newtheorem{lemma}[theorem]{Lemma}
\theoremstyle{remark}
\newtheorem{remark}[theorem]{Remark}
\newtheorem{example}[theorem]{Example}
\newcommand{\R}{\mathbb R}

\newcommand{\one}{\mathbf 1}
\newcommand{\im}{\operatorname{im}}
\newcommand{\supp}{\operatorname{supp}}
\newcommand{\diag}{\operatorname{diag}}

\newcommand{\cR}{\mathcal R}
\newcommand{\cD}{\mathcal D}
\newcommand{\cF}{\mathcal F}
\newcommand{\cZ}{\mathcal Z}
\newcommand{\Om}{\boldsymbol\Omega}
\newcommand{\norm}[1]{\left\lVert #1\right\rVert}
\newcommand{\abs}[1]{\left\lvert #1\right\rvert}

\newcommand{\doi}[1]{\mbox{\href{https://doi.org/#1}{doi:\,#1}}}

\title{Sharp locality costs for prescribed cochain transport on cycles}
\author{Qiushuang Liu\thanks{School of Mathematics and Statistics, Huazhong University of Science and Technology, 1037 Luoyu Road, Wuhan, Hubei 430074, China. Email: \href{mailto:d202580018@hust.edu.cn}{d202580018@hust.edu.cn}.}
\and Ning Zhang\thanks{School of Mathematics and Statistics, Huazhong University of Science and Technology, 1037 Luoyu Road, Wuhan, Hubei 430074, China. Corresponding author. Email: \href{mailto:nzhang2@hust.edu.cn}{nzhang2@hust.edu.cn}.}}
\date{}

\begin{document}
\maketitle
\begin{abstract}
A compatible edge transport on a cycle maps gradients to gradients, but the image of a constant edge field can have a gradient component. We fix a support for each row of the edge correction and find the smallest commutation defect needed to reduce this component to a given size. For independent rows, the Dirichlet torsional rigidity of each support gives the cost of prescribing its row sum. We give the unique minimizer at each leakage tolerance and show that consecutive supports are optimal for fixed row sizes. If column sums must also be preserved, the cost for translates of a fixed support depends on the Fourier frequency. The greatest common divisor of the cycle length and the differences between stencil offsets determines which modes can be corrected. For a consecutive stencil of fixed size, the ratio of the costs with and without column conservation grows linearly with the cycle length at the lowest nonzero frequency. On the six-cycle, changing offsets from $\{0,1\}$ to $\{0,2\}$ lowers the squared cost of removing a cosine mode from $15$ to $4$, but makes the alternating mode inaccessible.
\end{abstract}

\section{Introduction}

Let $B_n$ take a function on the vertices of an oriented $n$-cycle to its differences along the edges. If $S$ transports vertex values and $T$ transports edge values to an $m$-cycle, the identity $TB_n=B_mS$ says that taking differences commutes with transport. It determines $T$ on the space of gradients. Since these gradients have mean zero, the identity places no restriction on the image of the constant edge field. We call the gradient part of that image \emph{leakage}.

If all input edges are available, a rank-one correction removes any nonzero leakage and keeps the identity intact. This correction uses the mean of the input field. A row supported on a proper subset of the edges cannot compute that mean for every input. With the scalar transport $S$ fixed, how small can the commutation defect be if we prescribe both the support of each correction row and the allowed leakage?

For a single row with a prescribed sum, the minimum squared defect is the square of that sum divided by the Dirichlet torsional rigidity of its support. When the rows are independent, it remains to choose their sums. A run of $s$ edges has rigidity $s(s+1)(s+2)/12$. Splitting the run lowers its rigidity. This gives a sharp bound on the defect when each row has at most $s$ nonzero entries. Preserving column sums couples the rows. If the allowed supports are translates of one stencil, the Fourier transform separates the constraints into one problem per frequency. The modes with zero capacity determine the least possible leakage. The other modes determine the minimum defect at each feasible tolerance.

\subsection{Related work}

Commuting projections enter the Hodge decomposition in finite element exterior calculus \cite{AFW2010}. Falk and Winther construct local bounded cochain projections \cite{FW2014}. Ern et al.\ obtain local $L^2$-bounded commuting projections on Alfeld splits \cite{EGPV2026}. For transport of differential forms, Mullen et al.\ use discrete Lie advection \cite{Mullen2011}. A related matrix problem occurs in learned cochain Laplacians. Anwer, Chenaud, and Elizondo fix one differential and project the other onto the compatible operators in the Frobenius norm \cite[Definition~4.1 and Theorem~4.2]{ACE2026}. Our starting pair already satisfies the commutation identity. We change specified entries of the edge transport to control its action on constants.

The fixed-sum problem for one row uses the variational formula for torsional rigidity \cite[Section~3]{MP2023}. Bifulco and Mugnolo study $p$-torsion on combinatorial graphs \cite{BM2024}. The link between graph cycles and the kernel of the incidence matrix also gives the obstruction to an exact correction with proper row supports \cite{ZKVRM2018}. Minimizing over the row sums gives a quadratic problem with a norm bound. Van den Berg and Friedlander discuss Pareto frontiers for such problems \cite[Section~2.3]{BF2008}. When column sums are fixed, the two constraints at each frequency have the form used in minimum-variance beamforming \cite{LorenzBoyd}. Wang et al.\ study the loss of directivity when a null approaches the desired look direction \cite{Wang2022}.

\section{Prescribed transport and the correction problem}\label{sec:setup}

Index the vertices and edges of the oriented cycle $C_n$ by $\mathbb Z_n$, with $n\geq3$. Let $\one_n$ be the vector of ones and set
\begin{equation}\label{eq:cycle}
 (U_n x)_j=x_{j+1},\qquad B_n=I-U_n,\qquad
 Q_n=\frac{\one_n\one_n^\top}{n},\qquad P_n=I-Q_n.
\end{equation}
The entries of $B_nx$ sum to zero. Since $B_nx=0$ exactly when $x$ is constant, $B_n$ has rank $n-1$. It follows that
\[
 \im B_n=\one_n^\perp,\qquad \ker B_n^\top=\operatorname{span}\{\one_n\}.
\]
Here $P_n$ projects onto gradients (exact fields) and $Q_n$ onto constants (harmonic fields). All norms and projections below use Euclidean inner products and the unscaled $B_n$.

Let $m,n\geq3$, and fix $S,T\in\R^{m\times n}$ such that
\begin{equation}\label{eq:compat}
 TB_n=B_mS.
\end{equation}
Equation~\eqref{eq:compat} gives $T(\im B_n)\subseteq\im B_m$, so $Q_mTP_n=0$. For the action of $T$ on constants, write
\begin{equation}\label{eq:d}
 d=P_mT\one_n\in\one_m^\perp,\qquad
 D=P_mTQ_n=\frac{d\one_n^\top}{n},\qquad
 \ell_0=\norm{D}_F=\frac{\norm{d}_2}{\sqrt n}.
\end{equation}
Here $D$ maps the harmonic input to its gradient output. We measure leakage by the Frobenius norm of this block.

After a correction $R\in\R^{m\times n}$ the edge transport is $A=T-R$. Its commutation defect and leakage are
\begin{equation}\label{eq:metrics}
 \delta(R)=\norm{AB_n-B_mS}_F=\norm{RB_n}_F,
 \qquad
 \ell(R)=\norm{P_mAQ_n}_F
 =\frac{\norm{d-P_mR\one_n}_2}{\sqrt n}.
\end{equation}
Fix nonempty proper subsets $\Omega_i\subsetneq\mathbb Z_n$, $i=1,\ldots,m$, and define
\begin{equation}\label{eq:space}
 \cR_{\Om}=\{R\in\R^{m\times n}:\supp R_{i,:}\subseteq\Omega_i\},
 \qquad
 \cD_{\Om}(\varepsilon)=
 \min_{\substack{R\in\cR_{\Om}\\\ell(R)\leq\varepsilon}}\delta(R),
 \quad \varepsilon\geq0.
\end{equation}
In row $i$, $A$ agrees with $T$ outside $\Omega_i$. A bound on distance can be built into the choice of $\Omega_i$. We allow corrections of either sign. An extra condition such as $T-R\geq0$ entrywise can increase the minimum.

\begin{proposition}[Corrections that preserve commutation]\label{prop:obstruction}
The only $R\in\cR_{\Om}$ for which $(T-R)B_n=B_mS$ is $R=0$. If all entries are allowed, $R=D$ removes the leakage and preserves \eqref{eq:compat}.
\end{proposition}
\begin{proof}
Subtract $(T-R)B_n=B_mS$ from \eqref{eq:compat} to get $RB_n=0$. Each row of $R$ is then constant. Each row has a zero entry because its support is proper, so $R=0$. For the second claim, $DB_n=0$ follows from $\one_n^\top B_n=0$. Also $P_mDQ_n=D$, so $P_m(T-D)Q_n=0$.
\end{proof}

For $d\ne0$, $D$ has rank one and acts by $Dx=d(\one_n^\top x/n)$. Every nonzero row uses all input entries, though one evaluation of the mean suffices for the whole matrix. In the exact and harmonic decompositions of the source and target, $T-D$ is the block-diagonal part of $T$ \cite{Bhatia2000}.

\begin{example}[Nonnegative transports with prescribed leakage direction]\label{ex:family}
When $m=n$, let $a\in(0,1)^n$ and $D_a=\diag(a)$. Then
\begin{equation}\label{eq:family}
 S=I-D_aB_n,\qquad T=I-B_nD_a
\end{equation}
satisfy $TB_n=B_n-B_nD_aB_n=B_nS$. Both matrices have nonnegative entries. The rows of $S$ and the columns of $T$ each sum to one. Since $T\one_n=\one_n-B_na$, its leakage vector is $d=-B_na$. To realize a direction $d_*\in\one_n^\perp$, solve $B_nb=-d_*$ and set $a=\tfrac12\one_n+tb$. For all sufficiently small $t>0$, every entry of $a$ lies in $(0,1)$ and $d=td_*$.
\end{example}

\section{Correction energy for prescribed row supports}\label{sec:rows}

Let $L_n=B_nB_n^\top$. For each nonempty proper set $\Omega\subsetneq\mathbb Z_n$, put
\begin{equation}\label{eq:torsion}
 L_\Omega=L_n[\Omega,\Omega],\qquad
 g_\Omega=L_\Omega^{-1}\one_\Omega,\qquad
 \tau(\Omega)=\one_\Omega^\top g_\Omega.
\end{equation}
Here $\one_\Omega$ is the vector of ones on $\Omega$. If $v$ is a vector on $\Omega$ and $\tilde v$ its extension by zero, then $v^\top L_\Omega v=\norm{B_n^\top\tilde v}_2^2$. Zero energy forces $\tilde v$ to be constant on the cycle. This constant is zero outside $\Omega$, so $L_\Omega$ is positive definite. We call $\tau(\Omega)$ the capacity of $\Omega$. With our choice of $B_n$, it is the discrete Dirichlet torsional rigidity \cite{MP2023,BM2024}.

\begin{lemma}[Row energy at fixed sum]\label{lem:row}
For each $z\in\R$,
\begin{equation}\label{eq:rowmin}
 \min_{\substack{\supp r\subseteq\Omega\\r\one_n=z}}
 \norm{rB_n}_2^2=\frac{z^2}{\tau(\Omega)}.
\end{equation}
The unique minimizer has entries $(z/\tau(\Omega))g_\Omega^\top$ on $\Omega$ and zero entries elsewhere.
\end{lemma}
\begin{proof}
Put $v=r_\Omega^\top$. Its energy is $v^\top L_\Omega v$. Its sum is $\one_\Omega^\top v=g_\Omega^\top L_\Omega v$, so Cauchy--Schwarz gives
\[
 (\one_\Omega^\top v)^2\leq
 (g_\Omega^\top L_\Omega g_\Omega)(v^\top L_\Omega v)
 =\tau(\Omega)\,v^\top L_\Omega v.
\]
Equality requires $v$ to be a multiple of $g_\Omega$. The only such vector with sum $z$ is $v=zg_\Omega/\tau(\Omega)$, and it attains the bound.
\end{proof}

Write $\tau_i=\tau(\Omega_i)$ for the capacity of row $i$ and set
\begin{equation}\label{eq:H}
 W=\diag(\tau_1^{-1},\ldots,\tau_m^{-1}),\qquad
 H=W-\frac{W\one_m\one_m^\top W}{\one_m^\top W\one_m}.
\end{equation}
Since $H$ is symmetric and $H\one_m=0$, we have $HP_m=P_mH=H$.

\begin{theorem}[Energy for prescribed row supports]\label{thm:reduction}
For each $u\in\one_m^\perp$,
\begin{equation}\label{eq:reduction}
 \min_{\substack{R\in\cR_{\Om}\\P_mR\one_n=u}}\delta(R)^2
 =u^\top Hu.
\end{equation}
The form $u^\top Hu$ is positive definite on $\one_m^\perp$. For the unique minimizer $R(u)$, set
\begin{equation}\label{eq:zstar}
 c(u)=-\frac{\one_m^\top Wu}{\one_m^\top W\one_m},
 \qquad z(u)=u+c(u)\one_m.
\end{equation}
Then its row sums are $z(u)$ and its entries are
\begin{equation}\label{eq:attainer}
 R(u)_{i,\Omega_i}=\frac{z_i(u)}{\tau_i}g_{\Omega_i}^\top,
 \qquad R(u)_{i,\Omega_i^c}=0.
\end{equation}
At leakage tolerance $\varepsilon$, the minimum squared defect is
\begin{equation}\label{eq:ellipse}
 \cD_{\Om}(\varepsilon)^2=
 \min_{\substack{u\in\one_m^\perp\\
                  \norm{d-u}_2\leq\sqrt n\,\varepsilon}}u^\top Hu.
\end{equation}
\end{theorem}
\begin{proof}
First fix all row sums $z=R\one_n$. The rows can be chosen independently. By Lemma~\ref{lem:row}, their minimum energies add up to $z^\top Wz$. Now fix only $P_mz=u$. The possible row sums are $u+c\one_m$ for $c\in\R$. The derivative of their energy with respect to $c$ is $2\one_m^\top W(u+c\one_m)$. It vanishes at the value $c(u)$ in \eqref{eq:zstar}. Since $\one_m^\top W\one_m>0$, this is the unique minimum. Its value is $u^\top Hu$, and Lemma~\ref{lem:row} gives \eqref{eq:attainer}. If this energy is zero, then $u+c(u)\one_m=0$. Taking the projection onto $\one_m^\perp$ gives $u=0$.

By \eqref{eq:metrics}, a correction meets the leakage tolerance exactly when its projected row sums $u$ lie in the ball in \eqref{eq:ellipse}. Minimizing \eqref{eq:reduction} over this ball gives \eqref{eq:ellipse}. The ball is nonempty and compact, and $u^\top Hu$ is strictly convex on $\one_m^\perp$. This gives a unique $u$ and a unique correction $R(u)$.
\end{proof}

Only the capacities $\tau_i$ enter \eqref{eq:ellipse}. When they differ, the optimal constant $c(u)$ can be nonzero. In that case fixing $z=u$ would give a larger cost.

\begin{corollary}[Minimum defect at a given leakage]\label{cor:frontier}
Suppose $d\ne0$. Choose an orthonormal eigenbasis $v_1,\ldots,v_{m-1}$ of $H$ on $\one_m^\perp$. Write $Hv_j=h_jv_j$ and $a_j=v_j^\top d$. For $0<\varepsilon<\ell_0$, there is a unique $\lambda>0$ such that
\begin{equation}\label{eq:secular}
 n\varepsilon^2=\sum_{j=1}^{m-1}
       \frac{h_j^2a_j^2}{(h_j+\lambda)^2}.
\end{equation}
With
\begin{equation}\label{eq:ulambda}
 u_\lambda=\lambda(H+\lambda I)^{-1}d,
\end{equation}
the unique minimizer is $R(u_\lambda)$, with squared defect
\begin{equation}\label{eq:frontiercost}
 \cD_{\Om}(\varepsilon)^2
 =\sum_{j=1}^{m-1}\frac{h_j\lambda^2a_j^2}{(h_j+\lambda)^2}.
\end{equation}
At $\varepsilon=0$, the unique minimizer $R(d)$ has squared defect $d^\top Hd$. For $\varepsilon\geq\ell_0$, the unique minimizer is $R=0$. This last case covers every $\varepsilon\geq0$ when $d=0$.
\end{corollary}
\begin{proof}
The function $u^\top Hu+\lambda\norm{d-u}_2^2$ has a unique minimizer on $\one_m^\perp$ for each $\lambda>0$. Its normal equation is $(H+\lambda I)u=\lambda d$. The solution $u_\lambda$ in \eqref{eq:ulambda} has coefficient $\lambda a_j/(h_j+\lambda)$ along $v_j$. The right side of \eqref{eq:secular} is $\norm{d-u_\lambda}_2^2$. It is continuous in $\lambda$ and decreases strictly from $\norm d_2^2$ to zero because $d\ne0$ and each $h_j>0$. This proves existence and uniqueness of $\lambda$.

For this $\lambda$, every feasible $u$ satisfies $\norm{d-u}_2\leq\norm{d-u_\lambda}_2$. Comparing the penalized energies at $u$ and $u_\lambda$ gives
\[
 u^\top Hu-u_\lambda^\top Hu_\lambda\geq
 \lambda\bigl(\norm{d-u_\lambda}_2^2-\norm{d-u}_2^2\bigr)\geq0.
\]
By \eqref{eq:ellipse}, $u_\lambda$ is the unique constrained minimizer. Expanding the energy in the eigenbasis gives \eqref{eq:frontiercost}. At zero tolerance the only feasible $u$ is $d$. For $\varepsilon\geq\ell_0$, $R=0$ meets the tolerance, and Proposition~\ref{prop:obstruction} excludes any other correction of zero defect.
\end{proof}

\begin{proposition}[Straight and curved frontiers]\label{prop:curvature}
Suppose $d\ne0$. If $Hd=hd$, then
\[
 \cD_{\Om}(\varepsilon)=\sqrt{nh}\,(\ell_0-\varepsilon),
 \qquad 0\leq\varepsilon\leq\ell_0.
\]
If $d$ has components in two or more distinct eigenspaces of $H$, then $\cD_{\Om}$ is strictly convex on $(0,\ell_0)$.
\end{proposition}
\begin{proof}
If $Hd=hd$, then \eqref{eq:ulambda} and \eqref{eq:secular} give $u_\lambda=(1-\varepsilon/\ell_0)d$ for $0<\varepsilon<\ell_0$. Substituting this vector in \eqref{eq:ellipse} gives the stated line. The endpoint values follow from Corollary~\ref{cor:frontier}.

Suppose $d$ has nonzero components at two distinct eigenvalues. Choose two distinct tolerances $\varepsilon_1,\varepsilon_2$ in $(0,\ell_0)$ and let $u_1,u_2$ be their minimizers in \eqref{eq:ellipse}. By \eqref{eq:secular}, the parameters $\lambda_1,\lambda_2$ differ. At eigenvalue $h$, the component of $u_1$ is the component of $u_2$ times $\lambda_1(h+\lambda_2)/[\lambda_2(h+\lambda_1)]$. This ratio differs at distinct eigenvalues, so $u_1$ and $u_2$ are not collinear. Neither are $H^{1/2}u_1$ and $H^{1/2}u_2$, since $H$ is positive definite on $\one_m^\perp$.

For $0<t<1$, the triangle inequality makes $tu_1+(1-t)u_2$ feasible at $t\varepsilon_1+(1-t)\varepsilon_2$. The defect $\norm{H^{1/2}(tu_1+(1-t)u_2)}_2$ is strictly less than $t\norm{H^{1/2}u_1}_2+(1-t)\norm{H^{1/2}u_2}_2$. Taking the minimum in \eqref{eq:ellipse} proves strict convexity.
\end{proof}

\section{Support shape and the number of nonzero entries}\label{sec:shape}

\begin{lemma}[Capacity of a cycle subset]\label{lem:runs}
Let $\Omega$ be a nonempty proper subset of $\mathbb Z_n$. If its maximal runs of consecutive sites have lengths $s_1,\ldots,s_k$, then
\begin{equation}\label{eq:runs}
 \tau(\Omega)=\sum_{\alpha=1}^k f(s_\alpha),
 \qquad f(s)=\frac{s(s+1)(s+2)}{12}.
\end{equation}
For a fixed number of sites, $\tau(\Omega)\leq f(|\Omega|)$, with equality exactly when $\Omega$ is a single run.
\end{lemma}
\begin{proof}
Ordering the sites by their runs splits $L_\Omega$ into diagonal blocks. The block $K_s$ for a run of length $s$ has diagonal entries $2$ and adjacent off-diagonal entries $-1$. The solution of $K_sv=\one$ is
\begin{equation}\label{eq:parabola}
 v_j=(K_s^{-1}\one)_j=\frac{j(s+1-j)}2,\qquad 1\leq j\leq s.
\end{equation}
With $v_0=v_{s+1}=0$, the entries satisfy $2v_j-v_{j-1}-v_{j+1}=1$ for $1\leq j\leq s$. The sum of the entries in \eqref{eq:parabola} is $f(s)$. Adding these sums over the blocks gives \eqref{eq:runs}. For two run lengths $a,b\geq1$,
\[
 f(a+b)-f(a)-f(b)=\frac{ab(a+b+2)}4>0.
\]
Each merge strictly increases the sum until a single term remains. This proves the bound and its equality condition.
\end{proof}

\begin{theorem}[Optimal supports for independent rows]\label{thm:shape}
Fix the sizes $|\Omega_i|=s_i$, $1\leq s_i<n$. Taking each $\Omega_i$ to be a run of $s_i$ consecutive sites minimizes $\cD_{\Om}(\varepsilon)$ for every $d$ and every $\varepsilon\geq0$. The starting sites of the runs are arbitrary.

For a given family $\Om$, let $z^*$ be its vector of optimal row sums at tolerance $\varepsilon$. Its minimum cost equals that for consecutive supports if and only if
\begin{equation}\label{eq:shapeequality}
 z_i^*=0\quad\text{for each }i\text{ with }\tau_i<\tau_i^+,
 \qquad \tau_i^+=f(s_i).
\end{equation}
\end{theorem}
\begin{proof}
By Lemma~\ref{lem:row}, the squared cost is the minimum of
\[
 F(z)=\sum_i\frac{z_i^2}{\tau_i}
 \quad\text{over}\quad
 \norm{d-P_mz}_2\leq\sqrt n\,\varepsilon.
\]
Let $F^+$ be the same objective with weights $1/\tau_i^+$. Lemma~\ref{lem:runs} gives $\tau_i\leq\tau_i^+$, so $F^+\leq F$ throughout the common feasible set. If the minima agree, then $\min F^+\leq F^+(z^*)\leq F(z^*)=\min F$ forces $F^+(z^*)=F(z^*)$. A strict decrease in the weight of row $i$ then requires $z_i^*=0$.

If \eqref{eq:shapeequality} holds, the values and gradients of $F$ and $F^+$ agree at $z^*$. The minimum condition for $F$ gives $\nabla F(z^*)^\top(z-z^*)\geq0$ for every feasible $z$, since the feasible set is convex. The same condition holds for $F^+$. So $z^*$ also minimizes $F^+$, with the same minimum value. This proof applies to $\varepsilon=0$ as well.
\end{proof}

\begin{corollary}[Sharp bound for at most $s$ entries per row]\label{cor:cardinality}
Suppose each row of a real correction $R$ has at most $s$ nonzero entries, where $1\leq s<n$. Then
\begin{equation}\label{eq:cardinality}
 \delta(R)\geq
 \sqrt{\frac{12n}{s(s+1)(s+2)}}\,
 (\ell_0-\ell(R))_+.
\end{equation}
Here $x_+=\max\{x,0\}$. For every $d$ and every $0\leq\varepsilon\leq\ell_0$, equality is attained with $\ell(R)=\varepsilon$. When $d\ne0$ and $\ell(R)<\ell_0$, equality holds exactly when all three conditions below hold.
\begin{enumerate}[label=(\roman*)]
 \item The row sums are $R\one_n=\theta d$, where $\theta=1-\ell(R)/\ell_0$.
 \item Each row with $d_i\ne0$ is supported on $s$ consecutive sites and has the profile \eqref{eq:parabola}, scaled to have sum $\theta d_i$.
 \item Each row with $d_i=0$ vanishes.
\end{enumerate}
\end{corollary}
\begin{proof}
Set $z=R\one_n$ and $u=P_mz$. A nonzero row with $k\leq s$ entries in its support has capacity at most $f(k)\leq f(s)$ by Lemma~\ref{lem:runs}. Apply Lemma~\ref{lem:row} to these rows and add. Since $P_m$ is an orthogonal projection, $\norm u_2\leq\norm z_2$. The triangle inequality then gives
\[
 \delta(R)^2\geq\frac{\norm z_2^2}{f(s)}
 \geq\frac{\norm u_2^2}{f(s)},\qquad
 \norm u_2\geq\norm d_2-\norm{d-u}_2.
\]
Now $\norm d_2=\sqrt n\,\ell_0$ and $\norm{d-u}_2=\sqrt n\,\ell(R)$, which gives \eqref{eq:cardinality}.

For $d=0$, the only tolerance in the stated interval is zero, and $R=0$ attains the bound. For $d\ne0$, put $\theta=1-\varepsilon/\ell_0$. Place the profile \eqref{eq:parabola} on $s$ consecutive sites in each row and scale it to have sum $\theta d_i$. Then $z=u=\theta d$ because $d\perp\one_m$. This correction has leakage $\varepsilon$ and attains equality at each step.

For the converse, suppose $\ell(R)<\ell_0$ and equality holds in \eqref{eq:cardinality}. Equality for the projection gives $z=u$. Equality in the triangle inequality puts $u$ on the segment from $0$ to $d$, so $u=(1-\ell(R)/\ell_0)d$. Each row with $z_i\ne0$ must have capacity $f(s)$. The strict increase of $f$ forces its support to have size $s$. Lemma~\ref{lem:runs} makes the support a single run, and Lemma~\ref{lem:row} fixes the profile on it. A row with $z_i=0$ must have zero energy. Positive definiteness then makes the row zero.
\end{proof}

\begin{remark}[Effect on exact fields]
After an optimal row correction, $T-R$ can send an exact field to a field with nonzero mean. For example, take $m=n$ and $\Omega_i=\{i\}$. If $d\ne0$ and $0\leq\varepsilon<\ell_0$, the unique minimizer is $R=\theta\diag(d)$ with $\theta=1-\varepsilon/\ell_0$. Since $Q_nTP_n=0$ and $d\perp\one_n$,
\[
 Q_n(T-R)P_n=-\theta\one_n d^\top/n\ne0.
\]
The image of $B_n$ is $\one_n^\perp$, so this identity rules out $(T-R)B_n=B_nS'$ for every scalar map $S'$.
\end{remark}

\section{Conservative corrections on translated stencils}\label{sec:conservative}

Take $m=n$ and a nonempty proper stencil $\Omega\subsetneq\mathbb Z_n$. We restrict row $j$ of $R$ to $j+\Omega$ and keep the column sums of $T$ fixed. These constraints give
\begin{equation}\label{eq:conspace}
 R_{j,j+k}=0\quad(k\notin\Omega),\qquad \one_n^\top R=0,
\end{equation}
with indices modulo $n$. If $\one_n^\top T=\one_n^\top$, the corrected transport preserves the sum of the entries of each edge field. The column condition gives $Q_nR=0$, so $Q_n(T-R)P_n=0$. Let $B_n^\dagger$ be the Moore--Penrose inverse of $B_n$ and set
\[
 S_R=S-B_n^\dagger RB_n.
\]
Since $B_nB_n^\dagger=P_n$ and $P_nR=R$, we have $(T-R)B_n=B_nS_R$. For the prescribed map $S$, the defect is $\norm{RB_n}_F$ as in \eqref{eq:metrics}.

Write $G=L_\Omega^{-1}$ and $\tau=\one_\Omega^\top G\one_\Omega$. For $0\leq r<n$, define
\begin{equation}\label{eq:capacity}
 \omega_r=\frac{2\pi r}{n},\qquad
 \phi_r=(e^{\mathrm i\omega_r k})_{k\in\Omega},\qquad
 \kappa_r=\tau-
 \frac{\abs{\one_\Omega^\top G\phi_r}^2}{\phi_r^*G\phi_r}.
\end{equation}
The star denotes conjugate transpose. We use the Fourier transform
$\widehat u_r=n^{-1/2}\sum_j e^{-\mathrm i\omega_rj}u_j$.
Write $\cZ=\{r:\kappa_r=0\}$ for the frequencies of zero capacity and $\cF=\mathbb Z_n\setminus\cZ$ for the rest.

\begin{theorem}[Fourier energy of a conservative correction]\label{thm:fourier}
Given $u\in\R^n$, there is a correction satisfying \eqref{eq:conspace} with $R\one_n=u$ if and only if
\begin{equation}\label{eq:reachable}
 \widehat u_r=0\quad\text{for all }r\in\cZ.
\end{equation}
For each such $u$, the minimum squared defect is
\begin{equation}\label{eq:fourierenergy}
 \min_{\substack{R\text{ satisfies }\eqref{eq:conspace}\\R\one_n=u}}
 \norm{RB_n}_F^2
 =\sum_{r\in\cF}\frac{\abs{\widehat u_r}^2}{\kappa_r}.
\end{equation}
The minimizer is unique. Write $z_k(j)=R_{j,j+k}$ for $k\in\Omega$ and take its Fourier transform in $j$. The vector $\widehat z(r)=(\widehat z_k(r))_{k\in\Omega}$ vanishes for $r\in\cZ$. For $r\in\cF$,
\begin{equation}\label{eq:fourierattainer}
 \widehat z(r)=\frac{\widehat u_r}{\kappa_r}
 \left(G\one_\Omega-G\phi_r
       \frac{\phi_r^*G\one_\Omega}{\phi_r^*G\phi_r}\right).
\end{equation}
\end{theorem}
\begin{proof}
A cyclic shift carries the support of row $j$ back to $\Omega$ and preserves the quadratic form of $L_n$. With $z(j)=(z_k(j))_{k\in\Omega}$, Parseval's identity gives
\[
 \norm{RB_n}_F^2
 =\sum_j z(j)^\top L_\Omega z(j)
 =\sum_r\widehat z(r)^*L_\Omega\widehat z(r).
\]
Row $j$ sums to $\sum_k z_k(j)$ and column $j$ to $\sum_k z_k(j-k)$. Shifting $j$ to $j-k$ multiplies the Fourier coefficient by $e^{-\mathrm i\omega_r k}$. At frequency $r$ we must solve
\begin{equation}\label{eq:modeproblem}
 \min_z z^*L_\Omega z
 \quad\text{subject to}\quad
 \one_\Omega^\top z=\widehat u_r,\quad \phi_r^*z=0.
\end{equation}
By Cauchy--Schwarz for the inner product $x^*Gy$, $\kappa_r\geq0$, with equality exactly when $\phi_r$ is a multiple of $\one_\Omega$. In that case the two constraints force $\widehat u_r=0$. If $\widehat u_r=0$, positive definiteness of $L_\Omega$ gives the unique minimizer $z=0$.

Now take $r\in\cF$ and write $h_r$ for the vector in parentheses in \eqref{eq:fourierattainer}. It satisfies $\phi_r^*h_r=0$ and $\one_\Omega^\top h_r=\kappa_r$, so $z_0=\widehat u_r h_r/\kappa_r$ meets both constraints. Since $L_\Omega h_r$ is $\one_\Omega$ minus a multiple of $\phi_r$, we have $h_r^*L_\Omega h_r=\kappa_r$. Every other feasible vector has the form $z_0+w$ with $\one_\Omega^\top w=\phi_r^*w=0$. Then $w^*L_\Omega h_r=0$, which gives
\[
 (z_0+w)^*L_\Omega(z_0+w)
   =\frac{\abs{\widehat u_r}^2}{\kappa_r}+w^*L_\Omega w.
\]
Since $L_\Omega$ is positive definite, the unique minimum occurs at $w=0$. See also \cite{LorenzBoyd} for the general constrained quadratic problem.

For real $u$, the coefficients at $r$ and $-r$ are complex conjugates by \eqref{eq:fourierattainer}. They are real when $r=-r$ modulo $n$. The inverse transform gives a real matrix with row sums $u$, proving sufficiency. Adding the minimum energies gives \eqref{eq:fourierenergy}.
\end{proof}

\begin{corollary}[Inaccessible frequencies]\label{cor:gcd}
Fix $k_0\in\Omega$ and let
\[
 g=\gcd\bigl(n,\{k-k_0:k\in\Omega\}\bigr),
\]
so $g=n$ for a singleton. Then
\begin{equation}\label{eq:gcd}
 \cZ=\{0,n/g,2n/g,\ldots,(g-1)n/g\}.
\end{equation}
A vector occurs as the row sums of a conservative correction exactly when its entries sum to zero on each residue class modulo $g$. If $\Omega$ contains two consecutive offsets, every mean-zero vector occurs.
\end{corollary}
\begin{proof}
The entries of $\phi_r$ are equal exactly when $n$ divides $r(k-k_0)$ for each $k\in\Omega$. By B\'ezout's identity this holds exactly when $n\mid rg$, or $n/g\mid r$. This gives \eqref{eq:gcd}. Each of the $g$ modes in $\cZ$ is constant on each residue class modulo $g$. These modes are orthogonal, so they span the $g$-dimensional space of such vectors. A vector is orthogonal to that space if and only if its sum on each class is zero. Two consecutive offsets give $g=1$.
\end{proof}

Let $\cD^{\mathrm c}_\Omega(\varepsilon)$ be the minimum defect under \eqref{eq:conspace} and $\ell(R)\leq\varepsilon$, with value $+\infty$ if the constraints have no solution. Since $0\in\cZ$, every reachable $u=R\one_n$ has mean zero. Equation~\eqref{eq:metrics} then gives $\sqrt n\,\ell(R)=\norm{d-u}_2$. Set
\begin{equation}\label{eq:floor}
 \ell_{\min}^2=\frac1n\sum_{r\in\cZ}\abs{\widehat d_r}^2.
\end{equation}

\begin{corollary}[Conservative frontier]\label{cor:confrontier}
The minimum possible leakage is $\ell_{\min}$. For $\varepsilon\geq\ell_0$, the unique minimizer is $R=0$. At $\varepsilon=\ell_{\min}$, the optimal row sums satisfy $\widehat u_r=\widehat d_r$ on $\cF$ and $\widehat u_r=0$ on $\cZ$. The defect at this endpoint is given by
\begin{equation}\label{eq:conendpoint}
 (\cD^{\mathrm c}_{\Omega}(\ell_{\min}))^2
 =\sum_{r\in\cF}\frac{\abs{\widehat d_r}^2}{\kappa_r}.
\end{equation}
For $\ell_{\min}<\varepsilon<\ell_0$, there is a unique $\lambda>0$ such that
\begin{equation}\label{eq:consecular}
 n\varepsilon^2=
 \sum_{r\in\cZ}\abs{\widehat d_r}^2+
 \sum_{r\in\cF}\frac{\abs{\widehat d_r}^2}{(1+\lambda\kappa_r)^2}.
\end{equation}
The optimal row sums and squared defect are
\begin{align}
 \widehat u_r&=\frac{\lambda\kappa_r}{1+\lambda\kappa_r}\widehat d_r
       \quad(r\in\cF),\qquad \widehat u_r=0\quad(r\in\cZ),\label{eq:conu}\\
 (\cD^{\mathrm c}_{\Omega}(\varepsilon))^2
 &=\sum_{r\in\cF}
       \frac{\lambda^2\kappa_r\abs{\widehat d_r}^2}
            {(1+\lambda\kappa_r)^2}.\label{eq:concost}
\end{align}
At each feasible tolerance, \eqref{eq:fourierattainer} gives the unique minimizing matrix.
\end{corollary}
\begin{proof}
By Parseval's identity, $\norm{d-u}_2^2$ is at least $n\ell_{\min}^2$, the contribution of the frequencies in $\cZ$. Equality holds exactly when $\widehat u_r=\widehat d_r$ on $\cF$. These row sums are reachable, and \eqref{eq:fourierenergy} gives their cost. When $\varepsilon\geq\ell_0$, the zero matrix meets the tolerance. Proposition~\ref{prop:obstruction} shows that it alone has zero defect. These endpoint formulas also apply when $\ell_{\min}=\ell_0$.

For an interior tolerance, add $\lambda\norm{d-u}_2^2$ to the energy in \eqref{eq:fourierenergy}, with $\lambda>0$. Completing the square at each frequency gives the unique minimizer \eqref{eq:conu}. Its coefficients have conjugate symmetry, and its squared residual is the right side of \eqref{eq:consecular}. Since $\ell_{\min}<\ell_0$, at least one $\widehat d_r$ on $\cF$ is nonzero. The squared residual is continuous and falls strictly as $\lambda$ grows, from $n\ell_0^2$ at zero to $n\ell_{\min}^2$ in the limit. Choose $\lambda$ so that the residual norm is $\sqrt n\,\varepsilon$. Every other feasible vector has a strictly larger penalized value and a residual no larger than $\sqrt n\,\varepsilon$. Its energy must then be strictly larger. Substitution in \eqref{eq:fourierenergy} gives \eqref{eq:concost}.
\end{proof}

Let $\mu_a$ be the mean of $d$ on the class $j\equiv a\pmod g$. By Corollary~\ref{cor:gcd}, projection onto the modes in $\cZ$ replaces each entry of $d$ on that class by $\mu_a$. Each class has $n/g$ entries, so
\begin{equation}\label{eq:realfloor}
 \ell_{\min}^2=\frac1g\sum_{a=0}^{g-1}\mu_a^2.
\end{equation}

\section{The cost of conservation at low frequencies}\label{sec:low}

Suppose $\Omega$ has $s$ consecutive offsets, $2\leq s<n$. A shift of $\Omega$ multiplies every entry of $\phi_r$ by the same phase, so we may take $\Omega=\{1,\ldots,s\}$. Write $G_s=K_s^{-1}$ for the inverse of the Dirichlet path matrix in Lemma~\ref{lem:runs}. For real $\omega$, let $v(\omega)=(e^{\mathrm i\omega j})_{j=1}^s$ and set
\begin{equation}\label{eq:kcontinuous}
 \kappa_s(\omega)=f(s)-
 \frac{\abs{\one^\top G_s v(\omega)}^2}{v(\omega)^*G_sv(\omega)}.
\end{equation}
Then $\kappa_s(\omega_r)=\kappa_r$ in \eqref{eq:capacity}.

\begin{theorem}[Low-frequency coefficient]\label{thm:low}
For each fixed $s\geq2$,
\begin{equation}\label{eq:low}
 \kappa_s(\omega)=V_s\omega^2+O(\omega^4),\qquad
 V_s=\frac{s(s-1)(s+1)(s+2)(s+3)}{720},
 \quad\omega\longrightarrow0.
\end{equation}
Suppose $d_j=A\cos(2\pi j/n)+B\sin(2\pi j/n)$ for real $A,B$ with $A^2+B^2>0$. Use the same supports $\Om=(j+\Omega)_{j\in\mathbb Z_n}$ in both problems. For $0\leq\varepsilon<\ell_0$,
\begin{equation}\label{eq:ratiolaw}
 \frac{\cD^{\mathrm c}_{\Omega}(\varepsilon)}
      {\cD_{\Om}(\varepsilon)}
 =\sqrt{\frac{f(s)}{\kappa_s(2\pi/n)}}
 =\frac{\sqrt{60}}{2\pi\sqrt{(s-1)(s+3)}}\,n
    \bigl(1+O(n^{-2})\bigr)
\end{equation}
as $n\to\infty$ with $s$ fixed.
\end{theorem}
\begin{proof}
Write $\tau=\one^\top G_s\one=f(s)$ and $b=(1,\ldots,s)^\top$. To expand \eqref{eq:kcontinuous}, subtract the $G_s$-orthogonal projection of $v(\omega)$ onto $\one$. The remainder is
\[
 w(\omega)=v(\omega)-\frac{\one^\top G_s v(\omega)}{\tau}\one
 =\mathrm i\omega\left(b-\frac{\one^\top G_sb}{\tau}\one\right)+O(\omega^2).
\]
We have $\kappa_s(\omega)=\tau\, w(\omega)^*G_sw(\omega)/(v(\omega)^*G_sv(\omega))$. The denominator equals $\tau$ at zero. Both quadratic forms are even analytic functions of real $\omega$ because $v(-\omega)=\overline{v(\omega)}$ and $G_s$ is real symmetric. The odd powers vanish. The remainder after the quadratic term is $O(\omega^4)$, and the quadratic coefficient is
\begin{equation}\label{eq:variance}
 V_s=b^\top G_sb-\frac{(\one^\top G_sb)^2}{\tau}.
\end{equation}

Set $a=(s+1)/2$ and $x_j=j-a$. Reflection about $a$ fixes $G_s\one$ and sends $x$ to $-x$. This gives $\one^\top G_sx=0$, so \eqref{eq:variance} reduces to $V_s=x^\top G_sx$. The cubic $y_j=x_j(a^2-x_j^2)/6$ satisfies
\[
 y_0=y_{s+1}=0,\qquad 2y_j-y_{j-1}-y_{j+1}=x_j
 \quad(1\leq j\leq s),
\]
so $(G_sx)_j=y_j$ for $1\leq j\leq s$. Using the sums
\[
 \sum_{j=1}^s x_j^2=\frac{s(s^2-1)}{12},\qquad
 \sum_{j=1}^s x_j^4=\frac{s(s^2-1)(3s^2-7)}{240}
\]
in $V_s=\sum_j x_jy_j=(a^2\sum_jx_j^2-\sum_jx_j^4)/6$ gives \eqref{eq:low}.

For the given $d$, Corollary~\ref{cor:confrontier} places the optimal row sums in the real span of the first sine and cosine modes. Both frequencies have capacity $\kappa_s(2\pi/n)>0$. On this span the squared cost of $u$ is $\norm{u}_2^2/\kappa_s(2\pi/n)$. The vector of least norm within distance $\sqrt n\,\varepsilon$ of $d$ is $(1-\varepsilon/\ell_0)d$. Its cost is $\sqrt{n/\kappa_s(2\pi/n)}(\ell_0-\varepsilon)$. For independent rows the common capacity is $f(s)$, giving cost $\sqrt{n/f(s)}(\ell_0-\varepsilon)$. Dividing and using \eqref{eq:low} gives \eqref{eq:ratiolaw}.
\end{proof}

Scaling both incidence matrices by $c\ne0$ multiplies both costs by $\abs{c}$. Their ratio is unchanged.

\subsection{Two stencils on the six-cycle}

For $\Omega=\{0,1\}$, the inverse Dirichlet matrix is
$G=\tfrac13\bigl(\begin{smallmatrix}2&1\\1&2\end{smallmatrix}\bigr)$. Formula~\eqref{eq:capacity} gives
\begin{equation}\label{eq:two}
 \tau_{\{0,1\}}=2,\qquad
 \kappa_{\{0,1\}}(\omega)=\frac{1-\cos\omega}{2+\cos\omega}.
\end{equation}
For nonadjacent offsets $\{0,k\}$ we have $G=\tfrac12 I$ and
\begin{equation}\label{eq:separated}
 \tau_{\{0,k\}}=1,\qquad
 \kappa_{\{0,k\}}(\omega)=\sin^2(k\omega/2).
\end{equation}

\begin{example}[A reversal of stencil costs on $C_6$]\label{ex:six}
Compare $\Omega_a=\{0,1\}$ and $\Omega_b=\{0,2\}$ for $d^{(1)}_j=\cos(\pi j/3)$, $0\leq j<6$. This vector has squared norm $3$ and is supported in Fourier space at $r=1,5$. The two stencils have capacities $1/5$ and $3/4$ at both frequencies. By \eqref{eq:conendpoint}, complete removal costs $3/(1/5)=15$ and $3/(3/4)=4$ in squared defect. With independent rows the squared defects are $3/2$ and $3$. Fixing the column sums reverses the order.

For $d^{(3)}_j=(-1)^j$, the squared norm is $6$ and the only frequency is $r=3$. The capacity of $\Omega_a$ there is $2$, giving squared defect $6/2=3$. For $\Omega_b$, the reachable row sums have mean zero on each parity class. The means of $d^{(3)}$ are $1$ and $-1$, so \eqref{eq:realfloor} gives $\ell_{\min}=1$ and complete removal is impossible.

For either vector, $T=I+d\one_6^\top/6$ and $S=I$ satisfy \eqref{eq:compat} and give leakage vector $d$. For all sufficiently small $t>0$, Example~\ref{ex:family} gives nonnegative conservative transports with leakage vector $t d$. This change multiplies each finite entry in Table~\ref{tab:six} by $t^2$.
\end{example}

\begin{figure}[htbp]
\centering
\includegraphics[width=\linewidth]{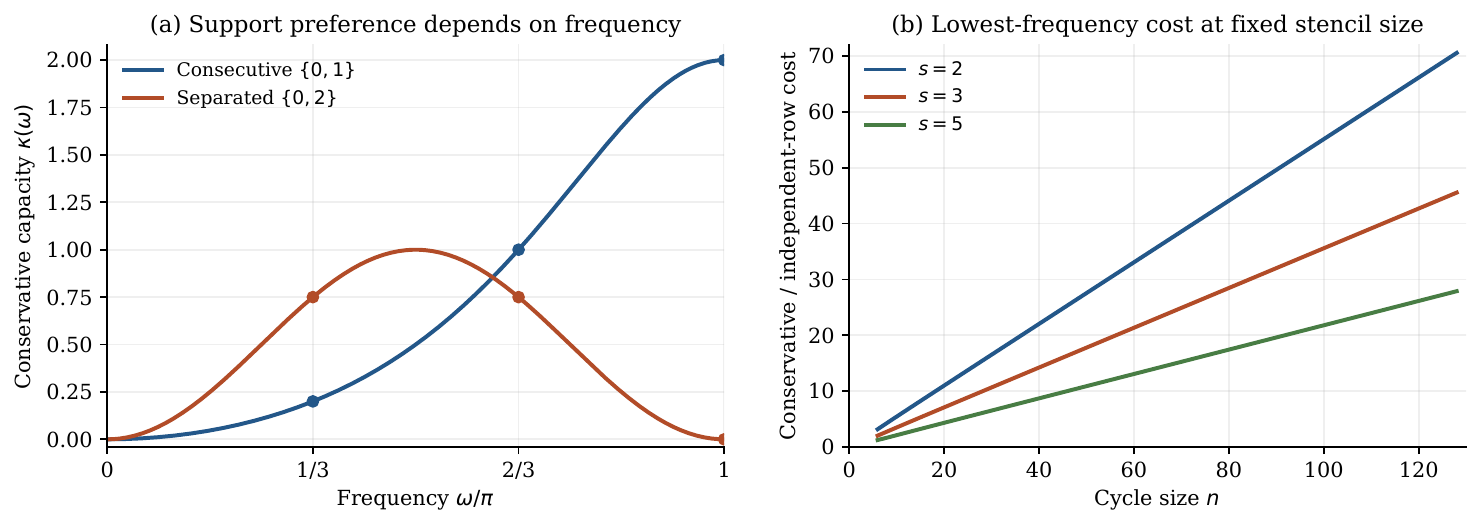}
\caption{Capacities of $\{0,1\}$ and $\{0,2\}$ as functions of frequency (left), with dots at $\pi/3$, $2\pi/3$ and $\pi$ on $C_6$. The solid curves on the right give the lowest-frequency cost ratio for $s=2,3,5$. The dashed lines give its leading term for large $n$.}\label{fig:capacity}
\end{figure}

Figure~\ref{fig:capacity} plots \eqref{eq:two}, \eqref{eq:separated} and the ratio \eqref{eq:ratiolaw}.

\begin{table}[htbp]
\centering
\caption{Minimum squared defect for complete leakage removal on $C_6$.}\label{tab:six}
\begin{tabular}{llrr}
\toprule
Leakage vector & Constraint & $\{0,1\}$ & $\{0,2\}$\\
\midrule
$d^{(1)}$ & Independent rows & $3/2$ & $3$\\
$d^{(1)}$ & Column sums preserved & $15$ & $4$\\
$d^{(3)}$ & Independent rows & $3$ & $6$\\
$d^{(3)}$ & Column sums preserved & $3$ & Infeasible\\
\bottomrule
\end{tabular}
\end{table}

\paragraph{Supplementary files.}
The Python scripts check the six-cycle example in exact arithmetic, solve the constrained problems directly for comparison, and generate Figure~\ref{fig:capacity}.

\paragraph{Computational assistance.}
ChatGPT (OpenAI) was used for language refinement and consistency checks. The authors reviewed and verified all content and take full responsibility for the final manuscript.

\end{document}